\documentclass[11pt]{amsart}
\usepackage{graphicx}
\usepackage{amssymb,amscd,amsthm,amsxtra}
\usepackage{latexsym}
\usepackage{epsfig}
\usepackage{amsmath}
\usepackage{bm}
\usepackage[dvipsnames,svgnames,table]{xcolor}
\usepackage[linktocpage=true,colorlinks=true,linkcolor=Blue,citecolor=BrickRed,urlcolor=RoyalBlue]{hyperref}
\usepackage[alphabetic]{amsrefs}
\usepackage[colorinlistoftodos,prependcaption,textsize=tiny]{todonotes}
\usepackage[mathscr]{euscript} 
\usepackage{mathrsfs} 
\usepackage{pxfonts}
\usepackage[varg]{txfonts}
\usepackage{esint}
\usepackage{tikz}
\usepackage{verbatim}
\usepackage{setspace}
\usepackage[normalem]{ulem}

\title[Runge approximation for the $p$-Laplace equation]{Runge approximation for the $p$-Laplace equation}

\author[D. M. Pellegrino]{Daniel M. Pellegrino}
\address{Departamento de Matem\'atica, Universidade Federal da Para\'iba,
Jo\~ao Pessoa, PB, Brazil}
\email{daniel.pellegrino@academico.ufpb.br}

\author[E. V. Teixeira]{Eduardo V. Teixeira}
\address{Department of Mathematics, Oklahoma State University,\newline
401 Mathematical Sciences, Stillwater, OK 74078, USA}
\email{eduardo.teixeira@okstate.edu}

\newtheorem{theorem}{Theorem}

\newtheorem{lemma}{Lemma}[section]

\newtheorem{proposition}{Proposition}[section]

\DeclareMathOperator{\Tr}{Tr}
\DeclareMathOperator{\Id}{Id}

\newcommand{\Z}{\mathbb{Z}}
\newcommand{\R}{\mathbb{R}}

\newcommand{\eps}{\varepsilon}

\newcommand{\A}{\bm{A}}

\newcommand{\intav}[1]{\mathchoice 
  {\mathop{\vrule width 6pt height 3 pt depth -2.5pt \kern -8pt \intop}\nolimits_{\kern -6pt#1}} 
  {\mathop{\vrule width 5pt height 3 pt depth -2.6pt \kern -6pt \intop}\nolimits_{#1}}
  {\mathop{\vrule width 5pt height 3 pt depth -2.6pt \kern -6pt \intop}\nolimits_{#1}}
  {\mathop{\vrule width 5pt height 3 pt depth -2.6pt \kern -6pt \intop}\nolimits_{#1}}}

\numberwithin{equation}{section}
\newcommand{\Sn}{\mathbb{S}}
\newcommand{\Hp}{\mathcal{H}_p}
\newcommand{\G}{\mathcal{G}}
\newcommand{\B}{\mathcal{B}}
\DeclareMathOperator{\Div}{div}
\DeclareMathOperator{\esssupp}{ess\,supp}
\newcommand{\eqn}[1]{\refstepcounter{equation}\label{#1}%
  \leqno\hbox{\normalfont(\theequation)}}
\hypersetup{pdftitle={Runge approximation for the p-Laplace equation},
            pdfauthor={Daniel M. Pellegrino and Eduardo V. Teixeira}}

\begin{document}


\begin{abstract}
We establish a nonlinear counterpart of Runge’s classical approximation theorem for $p$-harmonic functions, valid in every dimension $n\ge 2$ and for the full range $1<p<\infty$. Namely, given a compact set $K\subset\mathbb{R}^n$, every function $p$-harmonic in a neighborhood of $K$ can be uniformly approximated on $K$, together with its gradient, by entire $p$-harmonic functions of polynomial growth if and only if $\mathbb{R}^n\setminus K$ is connected. The proof relies on a variational construction that prescribes, on a spherical cap, the limiting trace for $p>2$ and the limiting conormal derivative for $1<p<2$. Applications include exact interpolation of values and gradients on closed discrete sets and the recovery of inclusions in the nonlinear Calderón problem.
\end{abstract}

\date{\today}

\maketitle
\raggedbottom

\section{Introduction}\label{intro}

In his classical paper of 1885, Runge~\cite{runge} established that a function
holomorphic in a neighborhood of a compact set $K\subset\mathbb C$ can be
uniformly approximated on $K$ by polynomials, provided $\mathbb C\setminus K$
is connected. Of particular interest to us is the fact that the neighborhood
on which the function is defined may well be disconnected. Thus, given two
disjoint closed disks, one is at liberty to prescribe, quite independently,
a holomorphic function near each of them and approximate both, to any degree
of accuracy, by a single polynomial.

In the context of elliptic partial differential equations, a classical result
of Walsh~\cite{walsh} gives the corresponding approximation of harmonic
functions by harmonic polynomials. The subsequent developments due to
Lax~\cite{lax} and Malgrange~\cite{mal}, in the mid-fifties, brought to light a
fundamental connection between the approximation of local solutions by global
ones and the unique continuation property for the adjoint equation. The role
played by the topology of the set of approximation is readily understood in
the harmonic case. Indeed, the Newtonian potential of a measure supported
on $K$ and annihilating all harmonic polynomials vanishes in a neighborhood
of infinity. If $\R^n\setminus K$ is connected, unique continuation guarantees
that the potential is supported on $K$. An integration by parts then shows
that the measure annihilates every function harmonic in a neighborhood of $K$.

The possibility of prescribing the local behavior of a global solution has
led to a number of striking applications. One such example, of a geometric
nature, is the construction of knotted vortex lines by Enciso and
Peralta-Salas~\cite{eps}. In inverse problems, the interest in Runge
approximation stems, in part, from the need to produce solutions whose energy
is arbitrarily small in a given region and stays bounded away from zero in
another. We refer, for instance, to Gebauer~\cite{geb}, R\"uland and
Salo~\cite{rs} and Lassas, Liimatainen and Salo~\cite{lls}.

In this paper we investigate the validity of Runge's approximation theorem for
the Euler--Lagrange equation associated with the $p$-Dirichlet integral,
$$
 \Delta_p u:=\Div\big(|Du|^{p-2}Du\big)=0,\qquad 1<p<\infty.
 \eqn{pde}
$$
To appreciate some of the difficulties inherent in the nonlinear problem, let
$B'$ and $B''$ be two balls with disjoint closures, and consider the rather
elementary prescription
$$
             u\equiv 0\quad\hbox{near }\overline{B'},\qquad
             u\equiv 1\quad\hbox{near }\overline{B''}.
$$
Each constant is, of course, an entire solution of~\eqref{pde}. The difficulty
lies entirely in approximating the two constants simultaneously by a single
entire $p$-harmonic function, with small gradient on both balls. The lack of
a superposition principle is only part of the difficulty. For $p\ne 2$, the
linearization about the prescribed function is already degenerate or singular
at every point of the two balls.

For general data, an attempt to recover the classical duality argument by
way of linearization would require rather precise information on the behavior
of the gradient near the critical set. In the plane, the quasiregularity of the
complex gradient, established by Bojarski and Iwaniec~\cite{bi}, yields unique
continuation from an open set. In dimensions $n\ge3$ it is still unknown, in
general, whether a $p$-harmonic function which is constant on a ball is
necessarily constant throughout its connected domain of definition,
see, e.g., Granlund and Marola~\cite{gm}.

There is yet another issue, concerning the very formulation of the problem.
For the Laplace equation the class of harmonic polynomials coincides with
that of entire solutions of polynomial growth. For $p\ne 2$, Lewis~\cite{lewis}
showed that every $p$-harmonic polynomial in the plane is affine. More recently,
Manfredi and Sobral~\cite{ms} proved the same result in dimensions $n\ge 3$
for $p\ge n-1/13$. Our main result shows that, once the approximating class
is characterized in terms of growth at infinity, the topological condition
in Runge's classical theorem remains precisely the same for every $p$.

Throughout the paper, $n\ge 2$ and $1<p<\infty$. Given an open set
$G\subset\R^n$, we denote by $\Hp(G)$ the class of real-valued weak solutions
$u\in W^{1,p}_{\mathrm{loc}}(G)$ of~\eqref{pde}, endowed with the topology of
$C^1$ convergence on compact subsets of $G$. For $K\Subset G$ compact, we set
$$
             \|u\|_{1,K}:=\sup_K |u|+\sup_K |Du|.
$$
Our main result reads as follows.

\begin{theorem}[Runge approximation]\label{runge}
Let $K\subset\R^n$ be a compact set with connected complement and let
$u\in\Hp(G)$, where $G$ is an open neighborhood of $K$. Given $\eps>0$,
there exists an entire $p$-harmonic function $v$ of polynomial growth such that
$$
                         \|u-v\|_{1,K}<\eps.
$$
More generally, if $P$ is a compact metric space and $s\mapsto u_s\in\Hp(G)$
is continuous, there exists a continuous family $s\mapsto v_s\in\Hp(\R^n)$
of polynomial growth such that
$$
                      \sup_{s\in P}\|u_s-v_s\|_{1,K}<\eps.
$$
The functions $v_s$ may be chosen with a common homogeneous leading term at
infinity. More precisely, for some $k>1$ and a $k$-homogeneous function
$U\in\Hp(\R^n)$, with $DU\ne 0$ in $\R^n\setminus\{0\}$, we have
$$
        R^{-k}v_s(R\,\cdot)\longrightarrow U
        \quad\hbox{in } C^1_{\mathrm{loc}}(\R^n),\qquad R\to\infty,
 \eqn{profile}
$$
uniformly in $s\in P$.

Conversely, if $\R^n\setminus K$ is disconnected, there exists a $p$-harmonic
function in a neighborhood of $K$ whose gradient cannot be uniformly
approximated on $K$ by gradients of entire $p$-harmonic functions, even
without any growth restriction.
\end{theorem}

It is worth noticing that Theorem~\ref{runge} imposes no regularity
assumption on $K$ and no restriction on the critical set of $u$. On the
other hand, by restricting~\eqref{profile} to the unit sphere one sees that
all the approximating functions have nonvanishing gradient outside a common
large ball. The degree of homogeneity $k$ may depend on the accuracy of
the approximation.

The role of the gradient in the converse is worth emphasizing. Already for
$p=2$, every continuous function on the unit sphere can be uniformly
approximated there by harmonic polynomials. Indeed, the restriction of any
polynomial to the sphere agrees with that of a harmonic polynomial, by the
classical decomposition into spherical harmonics.

\subsection{Applications}

For a linear equation, the attainable values and gradients at finitely many
points form a vector subspace of a finite dimensional space. Density, in this
case, suffices for exact interpolation. In the nonlinear setting, the continuous
dependence on the data in Theorem~\ref{runge} allows us to correct the
approximation error by a fixed point argument, even in the presence of
infinitely many interpolation conditions.

\begin{theorem}[Interpolation]\label{jets}
Let $Z\subset\R^n$ be a closed discrete set. Given arbitrary data
$(a_z,b_z)\in\R\times\R^n$, $z\in Z$, there exists an entire $p$-harmonic
function $v$ satisfying
$$
             v(z)=a_z\quad\hbox{and}\quad Dv(z)=b_z,\qquad z\in Z.
$$
If $Z$ is finite, $v$ may be chosen of polynomial growth.
\end{theorem}

Our second application concerns the recovery of inclusions from boundary
measurements. The classical Calder\'on problem, solved for smooth isotropic
conductivities in dimensions $n\ge3$ by Sylvester and Uhlmann~\cite{su} and
for bounded measurable uniformly elliptic conductivities in the plane by
Astala and P\"aiv\"arinta~\cite{ap}, has a natural nonlinear counterpart
associated with the equation
$$
                   \Div\big(\gamma(x)|Du|^{p-2}Du\big)=0.
$$
For uniqueness results involving smooth positive weights, we refer to
C\^arstea and Feizmohammadi~\cite{cf}, who linearize the equation about a
solution without critical points.

Of particular relevance to the present work are the papers of Brander,
Ilmavirta and Kar~\cite{bik} and Brander, Harrach, Kar and
Salo~\cite{bhks}*{p.~744}, who pointed out the significance of a Runge type
approximation theorem for the $p$-Laplace equation in the detection of
inclusions.
For a one-sided perturbation of a constant conductivity, the latter authors
recover the essential convex hull of the inclusion. Theorem~\ref{runge}
allows us to distinguish, for instance, an inclusion with a deep indentation
from its convex hull, provided the indentation can be reached from the
exterior. The pertinent geometric object is now
$$
       \widehat S:=\R^n\setminus U_\infty,
$$
where $U_\infty$ is the unbounded component of the complement of the compact
set $S$. In other words, $\widehat S$ is obtained by adjoining to $S$ all
bounded components of $\R^n\setminus S$.

To account also for perfectly conducting and perfectly insulating inclusions,
we consider the boundary energy
$$
 \mathcal Q_\gamma(f):=\inf_{\substack{v\in W^{1,p}(\Omega)\\ \Tr v=f}}
                       \int_\Omega\gamma |Dv|^p\,dx,
 \eqn{response}
$$
where $\gamma\colon\Omega\to[0,\infty]$ is measurable. On the set
$\{\gamma=\infty\}$ finite energy requires $Dv=0$ a.e., in which case the
contribution of this set to the integral is zero.

\begin{theorem}[Recovery of inclusions]\label{inverse}
Let $\Omega\subset\R^n$ be a bounded Lipschitz domain. Extend $\gamma$ by one
outside $\Omega$ and assume
$$
 S:=\esssupp(\gamma-1)\Subset\Omega.
$$
If either $0\le\gamma\le1$ a.e.\ or $1\le\gamma\le\infty$ a.e., then
$\mathcal Q_\gamma$ determines $\widehat S$. In particular, within the class
of such conductivities for which $\R^n\setminus S$ is connected,
$\mathcal Q_\gamma$ determines $S$ itself.
\end{theorem}

Here $x\in S$ if and only if $\{\gamma\ne1\}$ has positive measure in every
neighborhood of $x$. We stress that Theorem~\ref{inverse} requires no
regularity of $\partial S$ or quantitative lower bound on the jump of the
conductivity. For bounded, uniformly positive conductivities, the energy
in~\eqref{response} is given by the Dirichlet-to-Neumann map. The variational
formulation has the additional advantage of dispensing with the assumption
that the infimum in~\eqref{response} is attained.

The restriction in the last assertion is essential. In an otherwise
homogeneous medium, a perfectly insulating ball and a concentric perfectly
insulating shell of the same outer radius give identical boundary
energies~\cite{bik}*{\S1.3}. Indeed, filling the cavity with insulating
material can only decrease the energy. Conversely, any competitor for the
ball may be cut off to zero in the cavity at no energy cost, with the
transition confined to the shell.

\subsection{An outline of the proof}

At the core of our analysis is an approximation procedure which allows us
to enlarge the domain of definition of a $p$-harmonic function across a
portion of a sphere. In order to describe the main idea, let us denote by
$D$ the region where the solution $u$ is given and by $E$ the region to be
added. The freedom we have in $E$ is of fundamental importance. Indeed, we
may choose in this region a second $p$-harmonic function $U$, independently
of $u$, whose gradient never vanishes and whose rate of growth away from
the interface may be made arbitrarily large. It is about $U$ that we
linearize the equation. In this way the critical points of the function
one wishes to approximate play no role in the linearization.

From a heuristic viewpoint, let $z$ denote the logarithmic radial variable,
with $z=0$ on the interface and $z>0$ in $E$. If the gradient of $U$ in these
coordinates has size $e^{kz}$, the quadratic form associated with the
linearized equation carries, up to a geometric factor, the weight
$e^{(p-2)kz}$. For $p>2$ the elementary estimate
$$
  |w(0)|^2\le \frac{1}{(p-2)k}
     \int_0^\infty e^{(p-2)kz}|w'(z)|^2\,dz,\qquad w(\infty)=0,
$$
shows that a uniform bound on the weighted energy forces the trace of the
error to vanish as $k\to\infty$. For $1<p<2$ the situation changes
substantially. A perturbation with bounded gradient on a fixed strip now
costs only $O(k^{-1})$ in the quadratic energy. This observation allows us to
leave the trace free and prescribe the limiting conormal derivative. The
degeneracy and the singularity of the equation thus lead, quite naturally,
to a Dirichlet and a Neumann problem, respectively, on the portion of the
boundary across which the extension is performed.

There is a subtlety in carrying out this program. In view of the exponential
growth of the flux, an error which is very small in relative terms may still
be unbounded as $k\to\infty$. We construct simultaneously a function $W$ and
a divergence-free vector field $J$ in $E$ in such a way that
$$
 \int_E\left(\frac{|DW|^p}{p}+\frac{|J|^{p'}}{p'}-J\cdot DW\right)dx
                 \le \frac Ck,\qquad p'=\frac p{p-1}.
$$
For simplicity, we have written the estimate in Euclidean coordinates,
omitting a small perturbation of the interface. The integrand is nonnegative
and the first variation of the last term contributes only a boundary
integral. This allows us to obtain a solution of the original equation
across the interface by a single minimization. For $4/3<p<4$, $p\ne2$, the first
variation of the flux suffices. For the remaining exponents, the number of terms
required in the
expansion increases as $p$ approaches $1$ or $\infty$. A key observation is
that the equations determining all the corrections required by the above
estimate are coercive.

The oscillatory solutions introduced by Wolff~\cite{wolff} and subsequently
employed by Salo and Zhong~\cite{sz} in the study of boundary determination
provide a flat model for our construction. The use of spheres is particularly
convenient here. By moving a ball along paths in the complement of $K$ we
reduce the approximation problem to finitely many inward extensions. One
last extension, now in the outward direction, yields the desired entire
solution with precise asymptotic behavior at infinity. Both constructions
are governed by the same angular equation, up to a change in one constant.
The argument for $p\ne2$ neither assumes nor establishes unique
continuation from a ball.

The paper is organized as follows. In Section~\ref{geom} we give the geometric
reduction and prove the necessity of the topological assumption. The
variational argument is developed in Section~\ref{variational}. In
Sections~\ref{wave} and~\ref{error} we construct the homogeneous solutions
and the associated comparison fields, completing the proof of
Theorem~\ref{runge}. Section~\ref{apps} is devoted to the proofs of
Theorems~\ref{jets} and~\ref{inverse}.

\section{Geometric reduction of the approximation problem}\label{geom}

In this section we reduce the proof of Theorem~\ref{runge} to a local approximation
result across a portion of a sphere. We first show, by a simple comparison argument,
that the assumption on the complement of $K$ is necessary, regardless of the growth
allowed at infinity.

We shall make repeated use of the classical interior $C^{1,\alpha}$ estimates of
Uhlenbeck~\cite{uh} and Tolksdorf~\cite{tol}. In particular, a family of $p$-harmonic
functions locally bounded in $L^p(G)$ is precompact in $C^1_{\mathrm{loc}}(G)$, and
any limit is again $p$-harmonic. Throughout, we use the notation
$$
          \A(\xi):=|\xi|^{p-2}\xi,\qquad \A(0):=0.
$$

\subsection{Necessity of the topological condition}

Suppose $\R^n\setminus K$ is disconnected. Since $K$ is compact and $n\ge2$, its
complement has a bounded component $V$. Fix $y\in V$ and consider the function
$$
                 \Phi(x)=\int_1^{|x-y|}r^{(1-n)/(p-1)}\,dr
$$
Clearly, $\Phi$ is $p$-harmonic in a neighborhood of $K$ and $(x-y)\cdot D\Phi(x)>0$
on $K$. Thus, if $v$ is an entire $p$-harmonic function with $Dv$ sufficiently close
to $D\Phi$ on $K$, we have $(x-y)\cdot Dv(x)>0$ on $\partial V$. By compactness,
there exist $\lambda>1$, close to one, and $c>0$ such that
$$
              v\big(y+\lambda(x-y)\big)\ge v(x)+c
                                  \qquad (x\in\partial V).
$$
Since both functions are $p$-harmonic in $V$, the comparison principle yields the
same inequality throughout $V$. Evaluating at the center of dilation $y$ gives the
desired contradiction. Notice that no regularity of $\partial V$ is involved in the
argument. Indeed, upon replacing $c$ by $c/2$, the positive part of the reversed
difference has compact support in $V$.

\subsection{Approximation by harmonic polynomials}

We briefly discuss the case $p=2$. It is convenient to record first a geometric
observation which will also be used in Section~\ref{apps}. If $\R^n\setminus K$ is
connected and $G$ is an open neighborhood of $K$, there exists a compact set $K'$
with connected complement such that
$$
              K\subset\operatorname{int}K'\subset K'\subset G.
$$
Indeed, fix a large closed ball $C$ containing $K$ in its interior. Each point of
$C\setminus G$ can be joined to the exterior of $C$ by a path at positive distance
from $K$. The same is true, with half this distance, for all nearby points. By
compactness a common positive distance suffices. We may therefore take for $K'$ a
sufficiently small closed neighborhood of $K$ together with all the bounded
components of its complement.

Let $\mu$ be a finite signed measure on $K'$ annihilating the harmonic polynomials.
For $|x|$ sufficiently large, the fundamental solution of the Laplacian with pole at
$x$ admits a uniformly convergent expansion on $K'$ in homogeneous harmonic
polynomials of the source variable. Thus the potential of $\mu$ vanishes near
infinity and, by unique continuation, off $K'$. Testing its distributional Laplacian
against a harmonic function near $K'$ multiplied by a cutoff identically one in a
neighborhood of $K'$, we conclude that $\mu$ annihilates all such functions. The
Hahn--Banach theorem gives uniform approximation on $K'$. Interior gradient estimates
then yield $C^1$ approximation on $K$.

For a compact family of functions it suffices to approximate finitely many of them
and use a partition of unity on $P$. To obtain~\eqref{profile}, we add to all the
approximants a common small multiple of a zonal harmonic polynomial of degree $k\ge
2$, larger than the degrees already used. One such polynomial is obtained by
averaging $\operatorname{Re}\big((x_1+ix_2)^k\big)$ with respect to normalized Haar measure
on the subgroup $\{Q\in O(n):Qe_1=e_1\}$. Its angular part $\phi$ takes the
values $1$ and $(-1)^k$ at the poles and satisfies
$$
       \phi''+(n-2)\cot\theta\,\phi'+k(k+n-2)\phi=0
$$
in $(0,\pi)$. By uniqueness for this ordinary differential equation, $\phi$ and
$\phi'$ cannot vanish simultaneously. This proves the assertion concerning the
gradient of the leading term.

\subsection{Extension across a spherical cap}

From now on, in the proof of Theorem~\ref{runge}, we assume $p\ne2$. Let $B=B_1(0)$
and $S_0=\partial B$. We denote by $D$ the open set where the solution is given, by
$E$ the region to be added and by $\Sigma$ the common interface. We shall consider
the following two configurations.
\begin{itemize}
\item[(i)] \emph{Inward extension.} Let $\Omega$ be a smooth bounded open set with
$0\notin\overline\Omega$. We assume that $\partial\Omega$ and $S_0$ meet
transversely, if at all, and set $D=\Omega\setminus\overline B$ and $E=\Omega\cap B$.
\item[(ii)] \emph{Outward extension.} In this case $\Omega=\R^n$, $D=B$ and
$E=\R^n\setminus\overline B$.
\end{itemize}
In either case $\Sigma=\Omega\cap S_0$. In (i) we allow the sets to have several
connected components. We keep the notation $P$ for a compact metric space.

\begin{proposition}\label{extension}
Let $s\mapsto u_s$, $s\in P$, be a continuous family of $p$-harmonic functions
defined in a common neighborhood of $\overline D$. Let $L\subset D$ and
$M\subset\Omega$ be compact sets, with $L\subset M$. Given $\eps>0$, there exist an
open neighborhood $G'$ of $M$ and a continuous family $s\mapsto v_s\in\Hp(G')$ such
that
$$
                  \sup_{s\in P}\|v_s-u_s\|_{1,L}<\eps.
$$
In case {\rm (ii)} we may take $G'=\R^n$ and choose the approximating functions so
that~\eqref{profile} holds.
\end{proposition}

\begin{proof}[Proof of Theorem~\ref{runge} assuming Proposition~\ref{extension}]
Let $C_0$ be a closed ball centered at the origin containing $K$ in its interior. It
suffices, in view of the outward extension in Proposition~\ref{extension}, to obtain
the desired approximation by functions defined in a neighborhood of $C_0$. To this
end we shall successively remove balls from $C_0$ and then apply the inward extension
in reverse order.

For each $y\in C_0\setminus G$, choose a path in $\R^n\setminus K$ joining a point
outside $C_0$ to $y$. Along this path take a finite chain of open balls of the same
radius, with closures disjoint from $K$ and with each center in the preceding ball.
The first center lies outside $C_0$ and the last one is $y$. By compactness, the last
balls of finitely many chains cover $C_0\setminus G$. Listing the balls in the order
of their chains as $B_1,\ldots,B_m$ and setting $C_i=C_{i-1}\setminus B_i$, we have
$$
       C_m\subset G,\qquad K\subset C_i,\qquad
                        \operatorname{center}(B_i)\notin C_{i-1}.
$$
Suppose that the family is already defined in an open neighborhood $G_i$ of $C_i$,
starting with $G_m=G$. The last condition above permits us to choose a smooth bounded
neighborhood $\Omega$ of $C_{i-1}$ satisfying
$$
    \operatorname{center}(B_i)\notin\overline\Omega,\qquad
                       \overline\Omega\setminus B_i\subset G_i .
$$
Indeed, by compactness both requirements hold in a sufficiently small neighborhood of
$C_{i-1}$. Transversality to $\partial B_i$ is achieved by choosing a common regular
value of a smooth cutoff and its restriction to the sphere. We now apply
Proposition~\ref{extension}\,(i), after translation and dilation, with $L=K$ and
$M=C_{i-1}$ in the original variables. This gives the desired family in a
neighborhood of $C_{i-1}$.

Iterating, we reach $C_0$ with a total error smaller than $\eps/2$ on $K$. A final
application of Proposition~\ref{extension}\,(ii) to $C_0$, with error smaller than
$\eps/2$, concludes the proof. Since $C_0$ is centered at the origin, rescaling
simply multiplies the leading term in~\eqref{profile} by a positive constant.
\end{proof}

\section{A variational approach to the extension problem}\label{variational}

In this section we prove Proposition~\ref{extension}, assuming the existence of two
auxiliary fields to be constructed in Sections~\ref{wave} and~\ref{error}. It is
convenient to treat both configurations simultaneously. We set $\iota=-1$ for the
inward extension and $\iota=1$ for the outward extension, and introduce the
parameters
$$
       a=\iota(n-p),\qquad q=p-1,\qquad b=p-2,\qquad
       \beta=bk+a,\qquad \delta=\min(1,q),
$$
where $k$ is a large positive parameter. The angular variable $\sigma$ belongs to
$S_0$ and $d\sigma$ denotes surface measure. In the coordinates $x=e^{\iota t}\sigma$
the $p$-energy divided by $p$ has density $e^{at}|(u_t,\nabla_\sigma u)|^p/p$
relative to $dt\,d\sigma$.

An important feature of the construction is that we allow a small radial perturbation
of the interface. Given a smooth function $\chi=\chi_k$ on $S_0$, let
$$
 z=t-\chi(\sigma),\qquad T_k(r\sigma)=e^{\iota\chi(\sigma)}r\sigma,\qquad T_k(0)=0.
$$
Thus the physical point corresponding to $(z,\sigma)$ is $T_k(e^{\iota z}\sigma)$. We
shall choose $\chi$ so that
$$
        \|\chi\|_\infty=o(1)\quad\hbox{and}\quad
        \|\nabla_\sigma\chi\|_\infty\le C.
$$
In particular, $T_k$ and $T_k^{-1}$ are uniformly Lipschitz and converge locally
uniformly to the identity. For a function $v$ in the original variables we write
$\widehat v=v\circ T_k$. When working on the cylinder we identify $v$ with
$v(T_k(e^{\iota z}\sigma))$, so that $v(0,\sigma)=\widehat v(\sigma)$. Set
$$
 \mathcal D=(\partial_z,\nabla_\sigma),\qquad
 \mathcal R(X_z,X_\sigma)=(X_z,X_\sigma-X_z\nabla_\sigma\chi).
$$
The energy density in the new coordinates and the associated difference in Young's
inequality are given, respectively, by
$$
 F(X)=e^{a(z+\chi)}\frac{|\mathcal R X|^p}{p},\qquad
                 \G(X,J)=F(X)+F^*(J)-J\cdot X ,
 \eqn{gap}
$$
where $F^*$ denotes the Legendre transform of $F$ with respect to $X$. In particular,
$\G(X,J)\ge0$, with equality precisely when $J=F_X(X)$. We have omitted the
dependence on $(z,\sigma)$ for simplicity. Since the flux is computed relative to
$dz\,d\sigma$, its divergence is $\partial_z J^z+\Div_\sigma J^\sigma$, and its
component in the direction of increasing $z$ across $z=0$ is $J^z$, relative to
$d\sigma$.

\subsection{The comparison fields}

The next lemma isolates the properties of the auxiliary fields that enter the
variational argument. The estimates are uniform with respect to $s\in P$. The
constants may depend on the prescribed family and on the parameter $\eta$.

\begin{lemma}\label{fields}
Let $s\mapsto f_s\in C(S_0)$ and $s\mapsto h_s\in L^{p'}(S_0)$ be continuous, with
$\int_{S_0}h_s\,d\sigma=0$ in the outward case. Given $\eta>0$, there exist a
sequence $k\to\infty$, functions $\chi_k$ as above, and smooth functions $W=W_{k,s}$
and vector fields $J=J_{k,s}$ on $z\ge0$, depending continuously on $s$ in the
$C^\infty_{\mathrm{loc}}$ topology, satisfying
$$
 \Div J=0,\qquad \int_{z>0}\G(\mathcal D W,J)\,dz\,d\sigma\le C/k,
 \qquad
 \|W(0)\|_{W^{1,p}}+\|J(0)\|_{p'}\le C.
 \eqn{pair}
$$
There are functions $H=H_k\ge c>0$ with $\int_{S_0}H^p\,d\sigma\le C$ such that
$$
 |W(0)|+|\mathcal D W(0)|\le C H,\qquad
           |\mathcal D W|\asymp e^{kz}H\quad(z\ge L_0/k)
 \eqn{size}
$$
for a fixed $L_0$. The following assertions hold for the interface data.
\begin{itemize}
\item[(i)] If $p>2$, then $W(0)=g_{k,s}+o_{L^p}(1)$, where
$\|g_{k,s}-f_s\|_\infty\le\eta$.
\item[(ii)] If $1<p<2$ and $s_k\to s$, then every weak $L^{p'}$ limit $h$ of
$J^z_{k,s_k}(0)$ satisfies $\|h-h_s\|_{p'}\le\eta$.
\end{itemize}
In the outward case $\int_{S_0}J^z(0)\,d\sigma=0$ exactly. For each fixed $k$ in this
case there is a $k$-homogeneous $p$-harmonic function $U$, independent of $s$, with
gradient nonzero off the origin, such that
$$
       |W-U|+|\mathcal D(W-U)|=o(e^{kz})\qquad (z\to\infty)
 \eqn{leading}
$$
uniformly in $s$, with $U$ expressed in the same coordinates.
\end{lemma}

We postpone the proof of Lemma~\ref{fields} and record two elementary inequalities.
For every $1<p<\infty$, one has
$$
 \G(X,J)+\G(Y,J)\ge
               c e^{az} (|X|+|Y|)^{p-2}|X-Y|^2 .
 \eqn{mid}
$$
The right-hand side is understood to be zero if $X=Y=0$. To see this, subtract
$2\G((X+Y)/2,J)$ from the left-hand side. All terms involving $J$ cancel, and the
estimate follows from the uniform convexity inequality for $|\cdot|^p$. Indeed, by
homogeneity we may assume $|X|+|Y|=1$ and use strict convexity away from the diagonal
and the lower bound for the Hessian near the diagonal. For $1<p<2$ we also have
$$
 \G(X+Y,J)\le 2\G(X,J)+C e^{az}(|X|+|Y|)^{p-2}|Y|^2 .
 \eqn{second}
$$
This follows by adding $\G(X-Y,J)$ to the left-hand side and estimating the second
difference of $F$. For $|X|\le 2|Y|$ the estimate is immediate by homogeneity, while
for $|X|>2|Y|$ it follows from Taylor's formula. The bounds for $\mathcal R$ and
$\mathcal R^{-1}$ are uniform in both estimates.

\subsection{The minimization problem}

By a cutoff we may regard $u_s$ as a continuous family of compactly supported $C^1$
functions on $\R^n$, still solving~\eqref{pde} on a common neighborhood of $\overline
D$. Apply Lemma~\ref{fields} with
$$
          f_s(\sigma)=u_s(\sigma),\qquad
          h_s(\sigma)=\iota\A(Du_s(\sigma))\cdot\sigma .
$$
On $\Sigma$ the latter is the conormal pointing out of $D$. In the outward case its
integral is zero by the weak equation in a neighborhood of $\overline B$.

Let $D_k=T_kD$, $E_k=T_kE$ and $\Omega_k=T_k\Omega$. In the cylindrical coordinates
introduced above, $E_k$ is represented by the fixed set
$$
              \mathcal E=\{(z,\sigma):z>0,\ e^{\iota z}\sigma\in E\}.
$$
Integration on $\mathcal E$ will always be with respect to $dz\,d\sigma$. Consider
the functional
$$
  \mathcal I(v)=\frac1p\int_{D_k}|Dv|^p\,dx
    -\int_\Sigma J^z(0,\sigma)\widehat v(\sigma)\,d\sigma
    +\int_{\mathcal E}\G(\mathcal D v,J).
 \eqn{var}
$$
The admissible functions will belong to $W^{1,p}_{\mathrm{loc}}(\Omega_k)$ and hence
have matching traces at the interface. The choice of the sign in the boundary
integral is important. Indeed, for every $\varphi\in C^\infty_c(\Omega_k)$, the
divergence-free character of $J$ gives
$$
         \int_{\mathcal E}J\cdot\mathcal D\varphi
                =-\int_\Sigma J^z(0,\sigma)\widehat\varphi(\sigma)\,d\sigma .
 \eqn{sign}
$$
The minus sign is due to the orientation of the lower face of the cylinder.
Consequently, the two terms involving $J$ in the first variation of~\eqref{var}
cancel, leaving precisely the weak formulation of~\eqref{pde} in $\Omega_k$. This
observation also allows us to work on the whole space, where the individual integrals
defining the difference in~\eqref{gap} need not be finite.

We next construct a comparison function $V$. Fix a smooth radial cutoff $\zeta$, with
$0\le\zeta\le1$, identically one near $S_0$ and supported in $1/2<|x|<2$. When $p>2$
we preserve the values of $W$ on $E_k$ and adjust those of $u_s$ on $D_k$. More
precisely, we take $V=W$ on $E_k$ and set on $D$
$$
 \widehat V(r\sigma)=u_s(T_k(r\sigma))
       +\zeta(r)\big(W(0,\sigma)-u_s(T_k\sigma)\big).
 \eqn{plus}
$$
In the singular case $1<p<2$, we may perform the adjustment on the other side of the
interface. We set $V=u_s$ on $D_k$ and define on $\mathcal E$
$$
 V=W+Y,\qquad Y(z,\sigma)=\zeta(e^{\iota z})
                        \big(u_s(T_k\sigma)-W(0,\sigma)\big).
 \eqn{minus}
$$
The two traces agree in either construction. The bounds in Lemma~\ref{fields} give
$$
             \|V\|_{W^{1,p}(D_k)}\le C,\qquad
                  \int_{\mathcal E}\G(\mathcal D V,J)\le C/k .
 \eqn{comp}
$$
For the second estimate in the singular range, observe that $|\mathcal D Y|\le CH$.
In~\eqref{second} the cost of the increment is bounded by $CH^p$ for $0<z<L_0/k$ and
by $C e^{\beta z}H^p$ thereafter, by~\eqref{size}. Since $\beta\le-ck$ in this range,
integration gives~\eqref{comp}.

In the inward case we minimize~\eqref{var} in $V+W^{1,p}_0(\Omega_k)$.
By~\eqref{sign} this is simply the Dirichlet problem with trace $V$. In the outward
case minimize among $W^{1,p}_{\mathrm{loc}}(\R^n)$ functions of finite $\mathcal I$
subject to
$$
 \begin{array}{ll}
  \|v(z,\cdot)-W(z,\cdot)\|_{L^2(S_0)}\longrightarrow0
                         \quad(z\to\infty),&p>2,\\[3pt]
  \displaystyle\int_{B_{1/2}}(v-u_s)\,dx=0,&1<p<2 .
 \end{array}
 \eqn{norm}
$$
In the first condition we use the continuous $L^2(S_0)$ representative in $z$ on
compact intervals, given by one-dimensional Sobolev regularity. For large $k$,
$B_{1/2}\subset D_k$. The competitor just constructed is admissible. The second
normalization is legitimate because adding a constant leaves $\mathcal I$ unchanged
by the zero integral of $J^z(0)$.

We claim that every admissible $v$ with $\mathcal I(v)\le\mathcal I(V)+1$ satisfies a
uniform energy estimate. Upon pulling back to $D$, the constants in the trace and
Poincar\'e inequalities are uniform in $k$. In the inward case, each component of $D$
has a relatively open portion of its boundary on $\partial\Omega\setminus\overline
B$, as can be seen by following an outward ray up to its first exit from $\Omega$.
The trace of $v-V$ vanishes on the corresponding portions of $\partial D_k$. In the
outward case, since $J^z(0)$ has zero mean, we may subtract the average of $v$ over
$D_k$ in the boundary integral. In either case, by~\eqref{pair} and~\eqref{comp},
this integral is bounded in absolute value by $C(1+\|Dv\|_{L^p(D_k)})$. Young's
inequality now yields
$$
                   \int_{D_k}|Dv|^p+\int_{\mathcal E}\G(\mathcal D v,J)
                                 \le C .
 \eqn{bounds}
$$
Writing $w=v-W$ on $\mathcal E$, we infer from~\eqref{mid} that
$$
   \int_{\mathcal E}e^{az}(|\mathcal D v|+|\mathcal D W|)^{p-2}
                                 |\mathcal D w|^2\le C .
 \eqn{distance}
$$

Assume first that $p>2$. In the inward case we extend $w$ by zero to the rest
of the cylinder $\{z>0\}$. Since $V=W$ on $E_k$, this amounts to restricting
the zero extension of $v-V\in W^{1,p}_0(\Omega_k)$ to the cylinder. We infer from~\eqref{size}
and~\eqref{distance} that
$$
           \int_{z>0}e^{\beta z}|\mathcal D w|^2\,dz\,d\sigma\le C.
$$
Indeed, on $0<z<L_0/k$,~\eqref{distance} controls the $L^p$ norm of $\mathcal D w$
and the weight is bounded, so the assertion follows from H\"older's inequality. On
$z\ge L_0/k$ we use $|\mathcal D W|^{p-2}\ge c e^{(p-2)kz}$. For $R>z\ge0$, the
fundamental theorem of calculus in $L^2(S_0)$ and the Cauchy--Schwarz
inequality give
$$
 \|w(z,\cdot)-w(R,\cdot)\|_2^2
 \le \frac{e^{-\beta z}-e^{-\beta R}}{\beta}
       \int_z^R e^{\beta t}\|\partial_t w(t,\cdot)\|_2^2\,dt .
$$
In the inward case $w(R,\cdot)$ vanishes for all sufficiently large $R$.
In the outward case it tends to zero in $L^2(S_0)$ by~\eqref{norm}.
Letting $R\to\infty$, we obtain
$$
                \|w(z,\cdot)\|_2^2\le C\beta^{-1}e^{-\beta z},
                           \qquad z\ge0 .
 \eqn{pin}
$$
In particular the trace at zero controls the missing additive constant in the outward
case. In the singular range this is already achieved by the mean in~\eqref{norm}. We
have proved in all cases
$$
                        \|v\|_{W^{1,p}(D_k)}\le C.
 \eqn{Dcontrol}
$$

These estimates also give existence on the whole space. For fixed $k$, the inequality
$$
       \G(X,J)\ge c e^{az}|X|^p-C e^{-az/(p-1)}|J|^{p'}
$$
gives a local bound for the gradients of a minimizing sequence on every finite
cylinder. Together with~\eqref{Dcontrol} it yields local $W^{1,p}$ bounds. Passing to
a subsequence, we obtain a weak limit on bounded sets. For $p>2$ compactness of the
trace on each fixed slice allows us to pass to the limit in~\eqref{pin}, which gives
the condition at infinity in~\eqref{norm}. The mean constraint for $1<p<2$ is
preserved by weak convergence. By weak lower semicontinuity on finite cylinders and
the nonnegativity of $\G$, we obtain a minimizer by exhaustion. Strict convexity in
the gradient and~\eqref{norm} give uniqueness. Finally, by~\eqref{sign}, the
minimizer solves~\eqref{pde} against every compactly supported test function. When
the mean is prescribed we simply subtract a constant after taking the variation,
without changing $\mathcal I$. We denote the resulting solution by $v_{k,s}$.

\subsection{Asymptotic behavior and continuous dependence}

We fix $k$ throughout this subsection. In the inward case the assertion concerning
continuous dependence follows from the usual stability of the Dirichlet problem.
Indeed, the comparison functions defined in~\eqref{plus} and~\eqref{minus} depend
continuously on $s$ in $W^{1,p}(\Omega_k)$. Given $s_i\to s$, adding
$V_{k,s_i}-V_{k,s}$ to the minimizer for $s$ provides a competitor for $s_i$. This
gives the upper bound for the limiting energies, while the reverse inequality follows
by weak lower semicontinuity. Uniform convexity and interior regularity give
convergence in $W^{1,p}(\Omega_k)$ and in $C^1_{\mathrm{loc}}(\Omega_k)$.

In the outward case we first establish that~\eqref{distance} determines the leading
term at infinity. Let $v=v_{k,s}$ and consider, on the fixed annulus corresponding to
$-1<z<2$, the rescalings
$$
    v_j(z,\sigma)=e^{-kj}v(z+j,\sigma),\qquad
    W_j(z,\sigma)=e^{-kj}W(z+j,\sigma).
$$
Translation by $j$ in the variable $z$ corresponds to dilation by $e^j$ in the
original variables. By homogeneity and~\eqref{leading}, $W_j\to U$ in $C^1$ on this
annulus, uniformly in $s$. In particular, $|\mathcal D W_j|$ is bounded above and
away from zero for all large $j$. A change of variables in~\eqref{distance} yields
$$
 \int_{-1<z<2}(|\mathcal D v_j|+|\mathcal D W_j|)^{p-2}
       |\mathcal D(v_j-W_j)|^2\,dz\,d\sigma
                        \le C_k e^{-(a+pk)j}.
$$
Since $a+pk>0$, we conclude that $\mathcal D(v_j-W_j)\to0$ in $L^p$. For $p\ge 2$
this follows directly from the preceding inequality. For $1<p<2$, the integrand
controls $|\mathcal D(v_j-W_j)|^2$ where $|\mathcal D(v_j-W_j)|\le1$, and $|\mathcal
D(v_j-W_j)|^p$ elsewhere.

Let $a_j$ be the average of $v_j-W_j$ on the annulus. By Poincar\'e's inequality,
$v_j-a_j\to U$ in $L^p$. Since the functions $v_j-a_j$ are $p$-harmonic in the
original variables, interior compactness gives convergence in $C^1$ on $0\le z\le 1$.
Returning to the original scale, we obtain
$$
                    |\mathcal D(v-U)|=o(e^{kz})\qquad(z\to\infty).
 \eqn{tail}
$$
Since the same reasoning applies to arbitrary sequences $s_j\in P$, convergence is
uniform with respect to $s$. Upon integration along rays, using the uniform bound for
$v$ on fixed annuli, we also obtain $v-U=o(e^{kz})$. Thus $|v(x)|\le C_k(1+|x|)^k$.
This bound gives control near the origin in the rescaled variables, while the
asymptotic formula gives uniform convergence on every compact annulus. We
obtain~\eqref{profile} by one further application of the interior estimates.

To prove continuous dependence on the data, we shall use uniqueness in the class of
entire solutions satisfying~\eqref{distance} and~\eqref{norm}. Let $v,\widetilde v$
be two such solutions and set $w=v-\widetilde v$. By~\eqref{tail}, for $z$
sufficiently large the norm of every point on the segment joining $\mathcal D v$ and
$\mathcal D\widetilde v$ is comparable to $e^{kz}$. In particular,
$$
 \int_{z>1} e^{\beta z}|\mathcal D w|^2\,dz\,d\sigma<\infty,\qquad
 |F_X(\mathcal D v)-F_X(\mathcal D\widetilde v)|
                         \le C_k e^{\beta z}|\mathcal D w|
$$
where the first estimate follows from~\eqref{distance} applied to each solution, and
the second holds for all sufficiently large $z$. Let $\xi_j$ be a smooth cutoff,
identically one on $D_k$ and for $z\le j$, vanishing for $z\ge j+1$, with
$0\le\xi_j\le1$ and $|\xi_j'|\le C$. Denote by $c_j$ the average of $w$ over the
strip $j<z<j+1$. Testing the difference of the equations with $(w-c_j)\xi_j$ and
applying Poincar\'e's inequality on the strip, we bound the term involving $\xi_j'$
by
$$
             C_k\int_{j<z<j+1} e^{\beta z}|\mathcal D w|^2\,dz\,d\sigma
                          \longrightarrow0 .
$$
Here the ratio of the maximum and minimum of $e^{\beta z}$ on the strip is
independent of $j$. Strict monotonicity gives $Dv=D\widetilde v$ on every fixed ball,
and~\eqref{norm} determines the additive constant.

Now let $s_i\to s$. The estimates above give local compactness of $v_{k,s_i}$ in
$C^1$. Any subsequential limit satisfies~\eqref{distance} by exhaustion,
and~\eqref{norm} by~\eqref{pin} or the prescribed mean. By uniqueness, this limit
must coincide with $v_{k,s}$, as desired.

\subsection{Convergence to the prescribed solution}

In passing to the limit we shall use compactness of the traces on the fixed domain
$D$ and interior regularity of the solutions on the perturbed domains $D_k$.

\begin{proof}[Conclusion of the proof of Proposition~\ref{extension}]
Fix $\eta>0$ and let $k\to\infty$ along the sequence in Lemma~\ref{fields}. We allow
$s_k\to s$ and write $v_k=v_{k,s_k}$. In view of~\eqref{Dcontrol}, passing to a
subsequence if necessary, we have
$$
   \widehat v_k\rightharpoonup v\quad\hbox{in }W^{1,p}(D),
   \qquad \Tr\widehat v_k\to\Tr v\quad\hbox{in }L^p(\partial D).
$$
On the other hand, by interior compactness the original solutions $v_k$ converge
locally in $C^1(D)$ along a further subsequence. Since $T_k$ converges locally
uniformly to the identity, both limits agree in $D$. Hence $v\in\Hp(D)$ and, by
exhaustion,
$$
              \int_D |Dv|^p\le\liminf_k\int_{D_k}|Dv_k|^p .
 \eqn{lower}
$$
It is important that we have used the original solutions in deriving~\eqref{lower},
since the derivatives of $T_k$ may oscillate.

\smallskip
\noindent\emph{The degenerate case, $p>2$.}
By~\eqref{pin}, $\widehat v_k-W_{k,s_k}(0)\to0$ in $L^2(\Sigma)$. It follows from
Lemma~\ref{fields}\,(i) that $|v-u_s|\le\eta$ a.e.\ on $\Sigma$. To handle the
remaining portion of $\partial D$ in the inward case, we use the comparison functions
$V_k$ of~\eqref{plus}. In view of~\eqref{comp} we may assume $\widehat
V_k\rightharpoonup V_*$ in $W^{1,p}(D)$. By~\eqref{plus} and the uniform convergence
of $u_{s_k}\circ T_k$ to $u_s$ on bounded sets,
$$
           \big\|(|\widehat V_k-u_s|-\eta)_+\big\|_{L^p(D)}
                      \longrightarrow0.
$$
Indeed, the radial extension in~\eqref{plus} maps the $o_{L^p(S_0)}(1)$ term of
Lemma~\ref{fields}\,(i) into an $o_{L^p(D)}(1)$ term. Thus $|V_*-u_s|\le\eta$
a.e.\ in $D$ and, by truncation, the same holds in trace. Since $v$ and $V_*$ have
the same trace on $\partial D\setminus\Sigma$, comparison with $u_s\pm\eta$ gives, in
both configurations,
$$
                           |v-u_s|\le\eta\quad\hbox{in }D.
$$

\smallskip
\noindent\emph{The singular case, $1<p<2$.}
Let $h$ be a weak $L^{p'}(S_0)$ limit of $J^z_{k,s_k}(0)$. Comparing the minimizer
$v_k$ with the function in~\eqref{minus} and discarding the nonnegative integral over
$\mathcal E$, we obtain from~\eqref{comp} and~\eqref{lower}
$$
        \frac1p\int_D \big(|Dv|^p-|Du_s|^p\big)\,dx
                       \le\int_\Sigma h(v-u_s)\,d\sigma .
$$
Here the traces converge strongly, the prescribed gradients converge uniformly near
$\overline D$, and $|D_k\mathbin\triangle D|\to0$. The function $w=v-u_s$ has zero
trace on the inherited boundary in the inward problem and zero mean on $B_{1/2}$ in
the outward problem. In particular $\|w\|_{W^{1,p}(D)}\le C\|Dw\|_{L^p(D)}$. Since
$u_s$ solves the equation near $\overline D$,
$$
                \int_D\A(Du_s)\cdot Dw=\int_\Sigma h_s w\,d\sigma .
$$
One can justify the formula by mollifying the continuous divergence-free flux in that
neighborhood. Subtraction gives
$$
 0\le\int_D\left(\frac{|Dv|^p-|Du_s|^p}{p}-\A(Du_s)\cdot Dw\right)
                    \le C\eta\|Dw\|_{L^p(D)} .
 \eqn{strict}
$$
For $\eta\le1$, coercivity first gives a bound for $\|Dv\|_{L^p(D)}$ independent of
$\eta$. The integrand on the left of~\eqref{strict} is bounded below by
$c(|Dv|+|Du_s|)^{p-2}|Dw|^2$. Since H\"older's inequality gives
$$
 \|Dw\|_{L^p(D)}^2\le
 \left(\int_D (|Dv|+|Du_s|)^p\right)^{\frac{2-p}{p}}
 \int_D (|Dv|+|Du_s|)^{p-2}|Dw|^2,
$$
we conclude from~\eqref{strict} that $\|v-u_s\|_{W^{1,p}(D)}\le C\eta$.

In either case the limiting pairs $(v,u_s)$ are uniformly bounded in $L^p(D)$ and
their difference tends to zero in $L^p(D)$ as $\eta\to0$. By interior compactness, we
may choose $\eta$ so small that $\|v-u_s\|_{1,L}<\eps/2$ for every such pair. With
this choice fixed, the desired estimate with error less than $\eps$ holds for all
$s\in P$ and all sufficiently large $k$. Otherwise compactness of $P$ would yield a
sequence contradicting the previous conclusion. Finally, since $T_k^{-1}\to\Id$
locally uniformly, $\Omega_k$ contains $M$ for all sufficiently large $k$. This
concludes the proof.
\end{proof}

\section{Homogeneous solutions and the angular equation}\label{wave}

We now turn to the construction of the fields in Lemma~\ref{fields}. The starting
point is a family of sign-changing homogeneous $p$-harmonic functions of arbitrarily
large order of homogeneity. The planar examples go back to Krol'~\cite{krol}. In
higher dimensions, we refer to Akman, Lewis and Vogel~\cite{alv} for the axially
symmetric case, to Borghol and V\'eron~\cite{bv} and Porretta and V\'eron~\cite{pv}
for the spherical equation, and to Llorente, Manfredi, Troy and Wu~\cite{lmtw} for a
shooting argument in a half-space.

An important point in our analysis is that, although the homogeneous functions depend
on a single angular variable, the traces to be prescribed are arbitrary functions of
all the angular variables. We shall therefore need estimates for the full linearized
equation, uniform up to the two poles.

\subsection{The choice of the interface}

We first treat the case $m:=n-2\ge1$. Writing
$\sigma=(\cos\theta,\sin\theta\,\omega)$, $\omega\in\Sn^m$, we look for solutions of
the form
$$
    U=k^{-1}e^{kt}\phi(\theta),\qquad
             h^2=\phi^2+k^{-2}(\phi')^2 .
$$
Substituting in~\eqref{pde} and introducing the phase $\psi$, we have
$$
 (\sin^m\theta\,h^b\phi')'+k(qk+a)\sin^m\theta\,h^b\phi=0,\qquad
       \phi=h\cos\psi,\qquad \phi'/k=-h\sin\psi .
$$
Writing $C_1=\cos\psi$, $S_1=\sin\psi$, $d=1+b S_1^2$ gives
$$
 \psi'=\frac{qk+a C_1^2-m\cot\theta\, C_1 S_1}{d},
 \qquad
 (\log h)'=\frac{\beta C_1 S_1-m\cot\theta\,S_1^2}{d}.
 \eqn{phase}
$$
In particular $\min(1,q)\le d\le\max(1,q)$.

We consider the regular solution of~\eqref{phase} with $\psi(0)=0$. Since we shall
need estimates uniform in $k$ up to the pole, we give the details of the construction
on the scale $1/k$. In terms of $y=k\theta$, the first equation reads
$$
       \psi_y+m\psi/y=f_k(y,\psi).
$$
Expanding the trigonometric functions and $k^{-1}\cot(y/k)$ gives, on $|\psi|\le
C_0|y|$ in a small complex disk,
$$
                  f_k=q+a/k+O(|y|^2),\qquad
                  |\partial_\psi f_k|\le C|y|.
$$
On odd analytic functions with $\sup|\psi(y)/y|\le C_0$ the map
$$
         \psi\longmapsto y\int_0^1 r^m f_k(ry,\psi(ry))\,dr
$$
is a contraction in the indicated norm, provided we choose $C_0$ sufficiently large
and then the radius of the disk sufficiently small, independently of $k$. The fixed
point depends continuously on $k$. By the second equation in~\eqref{phase}, $h/h(0)$
is even and analytic in the same disk. Away from zero the system is regular up to
$\pi/2$.

For a small fixed $c_0>0$ and $c_0/k\le\theta\le\pi/2$, we have
$\psi'=qk/d+O(1/\theta)$. Hence $\psi(\pi/2)\to\infty$ as $k\to\infty$. By
continuity, we may choose a sequence of real numbers $k\to\infty$ along which
$\psi(\pi/2)\in\pi\Z$. In particular, $\phi'(\pi/2)=0$ and the even reflection of
$\phi$ across the equator gives a smooth solution on the whole sphere. We normalize
$h(\pi/2)=1$. In the outward case $U$ is homogeneous of degree $k$ and
$$
                             |DU(x)|=|x|^{k-1}h(\theta)>0
                                      \qquad (x\ne0).
$$
Setting $U(0)=0$ gives an entire weak solution, since the integral of the absolute
flux on $\partial B_r$ is $O_k(r^{n-1+(k-1)q})$.

In the original cylindrical coordinates the meridional block of the derivative of the
flux at $U$, after removal of the factor $e^{\beta t}h^b$, is
$$
             \begin{pmatrix}
              1+bC_1^2&-bC_1S_1\\
              -bC_1S_1&d
             \end{pmatrix}.
$$
The determinant of this matrix is $q$. In order to eliminate the mixed derivative in
the linearized equation, we make the change of variables $z=t-\chi(\theta)$, with
$$
             \chi'=-b C_1 S_1/d,\qquad \chi(\pi/2)=0 .
 \eqn{shear}
$$
There is a second, less apparent, consequence of the choice~\eqref{shear}. Set
$$
 H=e^{k\chi}h,\qquad \alpha=e^{\beta\chi}h^b=e^{a\chi}H^b,
                    \qquad w=\sin^m\theta\,\alpha .
$$
The terms of order $k$ in the logarithmic derivative of $\alpha$ cancel identically.
More precisely, by~\eqref{phase} and~\eqref{shear},
$$
            (\log\alpha)'=-bm\cot\theta\, S_1^2/d,\qquad
            (\log w)'=m\cot\theta/d .
 \eqn{cancel}
$$
The coefficients of the linearized equation in the new coordinates are
$$
 F_{XX}(\mathcal D U)=e^{\beta z}
      \begin{pmatrix}c&0\\0&B_\sigma\end{pmatrix},\qquad
 c=\frac{q\alpha}{d},\qquad
 B_\sigma=\alpha\big(I+(d-1)e_\theta\otimes e_\theta\big),
 \eqn{linear}
$$
where $e_\theta$ is the unit vector in the meridional direction. To
verify~\eqref{linear} it suffices to replace the original meridional derivative by
$\partial_\theta-\chi'\partial_z$ in the quadratic form above. In the sequel, the
letter $c$ in the angular equation stands for the weight defined in~\eqref{linear}.

\begin{lemma}\label{poles}
With $r_k=\sin\theta+k^{-1}$, one has
$$
 \|\chi\|_\infty\le C\log(2k)/k,\qquad
          \alpha\asymp r_k^{-mb/p},\qquad H\asymp r_k^{-m/p}.
 \eqn{pole-est}
$$
In particular $H$ is bounded below by a positive constant, $\int_{S_0}H^p\,d\sigma\le
C$, and $w\to\sin^{2m/p}\theta$ locally uniformly on $(0,\pi)$.
\end{lemma}
\begin{proof}
On $[c_0/k,\pi/2]$, differentiating the double angle functions in~\eqref{phase} gives
$$
 \frac1d-\frac2p=\frac b{2pqk}(\sin 2\psi)'
                       +O\big((k\theta)^{-1}\big),\qquad
 \chi'=\frac b{4qk}(\cos 2\psi)'
                       +O\big((k\theta)^{-1}\big).
 \eqn{average}
$$
Integration of the second identity, together with $|\chi'|\le C$, proves the bound
for $\chi$. Integrate the first against $\cot\theta$ from $u$ to $\pi/2$. Integration
by parts bounds the resulting integral by $C/(ku)$. Since
$w(\pi/2)=1$,~\eqref{cancel} yields
$$
             \left|\log\frac{w(u)}{\sin^{2m/p}u}\right|\le C/(ku).
$$
Below $c_0/k$ one has $S_1=O(k\theta)$, so $\alpha$ varies by a bounded factor
by~\eqref{cancel}. Reflection gives the estimates at the other pole. The identity
$\alpha=e^{a\chi}H^b$ now proves the bound for $H$, and $H^p\sin^m\theta\le C$ gives
the integral estimate.
\end{proof}

For later use, let us record a consequence of the above construction. On a geodesic
ball of radius $c_0/(4k)$ centered at $\sigma_0$, after rescaling to unit size, the
quantities
$$
 \frac{\alpha}{\alpha(\sigma_0)},\quad \frac{H}{H(\sigma_0)},\quad
 \frac{c}{\alpha},\quad \frac{B_\sigma}{\alpha},\quad
 \nabla_\sigma\chi,\quad (C_1,-S_1e_\theta)
$$
have uniformly bounded derivatives of every fixed order. The same holds for the
reciprocals of the first two functions. Away from the polar caps of radius comparable
to $1/k$, the assertion follows by differentiating~\eqref{phase} and~\eqref{shear}.
Near a pole we use the analytic construction in the variable $y=k\theta$, decreasing
$c_0$ if necessary. The coefficients of $e_\theta$ in the vector fields are odd
functions of $y$, while $d-1$ is even and vanishes to second order. This gives the
required bounds for the vectors and tensors in normal coordinates at the pole.

\subsection{The limiting angular spectrum}

The separated solutions of the linearized equation are $e^{\tau z}Y(\sigma)$, with
$$
          -\Div_\sigma(B_\sigma\nabla_\sigma Y)=\lambda cY,\qquad
                         \tau(\beta+\tau)=\lambda .
 \eqn{eig}
$$
For each fixed $k$ the angular operator is smooth and elliptic on the compact sphere.
For our purposes, however, it is essential to approximate prescribed data by a number
of eigenfunctions independent of $k$. The difficulty lies in the behavior of the
weights at the poles, where they may either degenerate or become unbounded as
$k\to\infty$.

\begin{lemma}\label{modes}
Along a subsequence, there exist eigenfunctions $Y_{k,i}$ of~\eqref{eig},
$i=0,1,\ldots$, with $Y_{k,0}\equiv1$, such that for each fixed $i$ the corresponding
eigenvalues remain bounded and $Y_{k,i}\to Y_{\infty,i}$ uniformly on $S_0$. The
linear span of $\{Y_{\infty,i}\}_{i\ge0}$ is dense in $C(S_0)$. Furthermore,
$$
             \|Y_{k,i}\|_\infty\le C_i,\qquad
             \|\nabla_\sigma^jY_{k,i}\|_\infty\le C_{i,j}k^{j-1},
                         \qquad j\ge1 .
 \eqn{der}
$$
In the singular case $1<p<2$, the weights $c$ converge weakly-$*$ in $L^\infty(S_0)$ to
$$
                    c_\infty=\frac{2q}{p}\sin^{2m/p-m}\theta .
 \eqn{measure}
$$
\end{lemma}
\begin{proof}
Fix a spherical harmonic of degree $\ell$ on $\Sn^m$ with eigenvalue
$\Lambda_\ell=\ell(\ell+m-1)$. Denote the meridional factor for the moment by $Y$.
Its equation is
$$
       -(wdY')'+\Lambda_\ell wY/\sin^2\theta=\lambda q wY/d.
 \eqn{meridian}
$$
The quadratic form in~\eqref{eig} separates with respect to the spherical harmonics
in $\omega$. For each fixed transverse harmonic, we arrange the regular
eigenfunctions of~\eqref{meridian} in order of increasing eigenvalue, starting with
index one, and normalize them to be orthonormal in $L^2(d\nu_k)$, where
$d\nu_k=qw\,d\theta/d$. For any fixed index the corresponding eigenvalues remain
bounded, as follows from the min--max principle applied to test functions supported
in a compact subinterval of $(0,\pi)$.

\smallskip
\noindent\emph{Uniform control at the poles.}
For bounded $\lambda$, the energy identity and~\eqref{meridian} give uniform bounds
for $Y$ and $Y'$ on compact subintervals of $(0,\pi)$. Indeed, we first bound $Y$ and
then $wdY'$ in $H^1$ on such intervals. If $\ell=0$, integration from zero and the
monotonicity of $w$ on the northern hemisphere, cf.~\eqref{cancel}, yield
$$
             |Y'(\theta)|\le C\theta\sup_{[0,\theta]}|Y|.
$$
Integration up to a small fixed $\theta_0$ bounds the supremum on $[0,\theta_0]$ by
$2|Y(\theta_0)|$.

If $\ell\ge1$, smoothness gives $Y(0)=0$. Choose $\theta_0>0$ so small that
$\Lambda_\ell/\sin^2\theta-\lambda q/d>0$ on $(0,\theta_0]$. Changing sign if
necessary, we may assume $Y(\theta_0)\ge0$. The maximum principle then gives $Y\ge0$
on $[0,\theta_0]$. Since $wdY'$ vanishes at zero, it follows from~\eqref{meridian}
that $Y'\ge0$ as well. The key observation here is that, in view of~\eqref{cancel},
we can rewrite~\eqref{meridian} as
$$
      \big(dY'+m\cot\theta\,Y\big)'=
             \left(\frac{\Lambda_\ell-m}{\sin^2\theta}
                             -\frac{\lambda q}{d}\right)Y .
 \eqn{poleidentity}
$$
Since $\Lambda_\ell\ge m$, integration backwards from $\theta_0$ gives
$$
        0\le dY'+m\cot\theta\,Y
        \le (dY'+m\cot\theta\,Y)(\theta_0)+C\theta_0Y(\theta_0)\le C .
$$
Both terms on the left are nonnegative. Thus $|Y'|+|Y|/\sin\theta\le C$ near the
pole. Reflection treats the other end. Including the transverse harmonic we have a
uniform Lipschitz bound on the whole sphere.

\smallskip
\noindent\emph{The limiting modes.}
By a diagonal argument, we may assume that for each fixed index the eigenvalues
converge and the eigenfunctions converge uniformly. To identify the limiting
equation, let us temporarily indicate the dependence on $k$ by writing $Y_k,w_k,d_k$.
By~\eqref{meridian} the fluxes $P_k=w_kd_kY_k'$ are locally equicontinuous in
$(0,\pi)$. Passing to a further subsequence, we may assume that $P_k\to P$ locally
uniformly. Since $w_k\to w_\infty:=\sin^{2m/p}\theta$ locally uniformly and
$1/d_k\rightharpoonup^*2/p$ by~\eqref{average}, we have, on compact subintervals of
$(0,\pi)$,
$$
             Y_k'=\frac{P_k}{w_k}\frac1{d_k}
                \ \rightharpoonup^*\ \frac{2P}{p\,w_\infty}.
$$
It follows that $P=(p/2)w_\infty Y'$. Passing to the limit in~\eqref{meridian} now
gives
$$
  -\frac p2(w_\infty Y')'+\Lambda_\ell w_\infty Y/\sin^2\theta
                       =\frac{2q}{p}\lambda w_\infty Y .
 \eqn{limit}
$$
Since $w_k$ is uniformly bounded, the measures $\nu_k$ converge weakly to
$(2q/p)w_\infty\,d\theta$. In particular, orthonormality is preserved in the limit.
When $p<2$, $\alpha$ is uniformly bounded by~\eqref{pole-est}, and the same argument
gives~\eqref{measure}.

For each fixed $\ell$ the limiting eigenvalues tend to infinity with the index.
Otherwise the estimates just proved would give an infinite orthonormal family with a
common Lipschitz bound, contradicting compactness. To verify completeness, fix $f\in
C^\infty_c(0,\pi)$. The square of the $L^2(\nu_k)$ error in projecting $f$ onto the
first $M$ eigenfunctions is bounded above by
$$
       \frac{\displaystyle\int_0^\pi w
        \left(d|f'|^2+\Lambda_\ell|f|^2/\sin^2\theta\right)d\theta}
                    {\lambda_{k,M+1}} .
$$
The numerator is bounded independently of $k$. Letting first $k\to\infty$ and then
$M\to\infty$, we obtain completeness in the limiting $L^2$ space, by density of
$C^\infty_c(0,\pi)$.

\smallskip
\noindent\emph{Uniform approximation.}
The passage from $L^2$ to uniform density is facilitated by the explicit form of the
limiting equation. Let $\rho_0=0$ and, for $\ell\ge1$, let $\rho_\ell$ be the
positive root of
$$
                \rho_\ell(\rho_\ell-1+2m/p)=2\Lambda_\ell/p .
$$
Notice that $\rho_1=1$ and $\rho_\ell\ge1$ for $\ell\ge1$. Dividing~\eqref{limit} by
$(p/2)w_\infty$ and setting $Y=\sin^{\rho_\ell}\theta\,P(\cos\theta)$ yields the
eigenvalue equation with eigenvalue $4q\lambda/p^2$ for the polynomial operator
$$
 -(1-x^2)P''+(1+2m/p+2\rho_\ell)xP'
                         +\rho_\ell(\rho_\ell+2m/p)P .
$$
This operator is triangular on monomials, with distinct diagonal entries
$(j+\rho_\ell)(j+\rho_\ell+2m/p)$. It therefore admits an eigenpolynomial of each
degree $j$. Multiplying any such eigenpolynomial by $\sin^{\rho_\ell}\theta$ gives a
finite linear combination of the limiting eigenfunctions. Indeed, integration by
parts in~\eqref{limit} gives orthogonality for distinct eigenvalues. The boundary
terms vanish since the profiles are Lipschitz and $w_\infty$ vanishes at both
endpoints. The assertion now follows from completeness and the divergence of the
limiting eigenvalues.

For $\ell=0$, polynomials in $\cos\theta$ approximate arbitrary continuous functions
of $\theta$. For $\ell\ge1$, their products with $\sin^{\rho_\ell}\theta$ approximate
every continuous function vanishing at the poles. To see this, simply cut off near
the endpoints before dividing by $\sin^{\rho_\ell}\theta$. Now a Cartesian monomial
restricts to $S_0$ as $\cos^j\theta\,\sin^d\theta\,P_d(\omega)$, where $P_d$
is homogeneous of degree $d$. Expanding $P_d|_{\Sn^m}$ in transverse harmonics
gives a finite sum. Every term of positive transverse degree has $d\ge1$,
so its meridional coefficient vanishes at both poles. The preceding
approximations thus apply term by term. Since the restrictions of Cartesian
polynomials are dense in $C(S_0)$, the desired uniform density follows.
We renormalize the constant mode to be identically one.

Finally, let $Y$ again denote the full eigenfunction, including its transverse
harmonic. On the rescaled balls considered after Lemma~\ref{poles}, the function
$k(Y-Y(\sigma_0))$ is uniformly bounded by the Lipschitz estimate. Upon division by
$\alpha(\sigma_0)$ the rescaled equation for this function is uniformly elliptic with
smooth bounded coefficients, and the right-hand side is a smooth bounded coefficient
times $\lambda Y/k$. Standard interior estimates, applied successively,
give~\eqref{der}.
\end{proof}

\subsection{The two-dimensional case}

In dimension two use a periodic angle and put $m=0$ in~\eqref{phase}. Start at zero
with $\psi=\chi=0$ and $h=1$. Choose $k\to\infty$ with $\psi(\pi)\in\pi\Z$ and
reflect $\phi,h,\chi$ evenly at the endpoints. This gives smooth periodic functions.
Equations~\eqref{cancel} and~\eqref{average}, now without the polar singularity, give
$\alpha=1$, $|\chi|\le C/k$ and $H\asymp1$. The change of variable
$$
            y(\theta)=\int_0^\theta d(v)^{-1}\,dv
                         =2\theta/p+O(k^{-1})
$$
turns $-(dY')'=\lambda qY/d$ into $-Y_{yy}=\lambda qY$ with period $y(2\pi)$. The
sines and cosines in $2\pi y/y(2\pi)$ converge to the ordinary Fourier modes with the
estimates~\eqref{der}. This proves the two lemmas also on the circle, with
$c_\infty=2q/p$.

\section{Approximation of the boundary data and the flux}\label{error}

We complete the proof of Lemma~\ref{fields}. Write
$$
      F_X(X)=e^{az}\B(\sigma,X),\qquad
      \B(\sigma,X)=e^{a\chi}\mathcal R^*\A(\mathcal R X),\qquad
      \mathcal D U=e^{kz}V(\sigma).
$$
Thus $|\mathcal R V|=H$ and $D_X\B(\sigma,V)=\operatorname{diag}(c,B_\sigma)$
by~\eqref{linear}. The sole large parameter in what follows is $k$, taken along the
sequence given by Lemma~\ref{modes}.

\subsection{Approximation by solutions of the linearized equation}

Retain finitely many angular modes and let $\tau_i$ be the larger root in~\eqref{eig}
corresponding to the $i$th mode. Since the retained eigenvalues are bounded,
$$
 \tau_i=\frac{\sqrt{\beta^2+4\lambda_i}-\beta}{2}
   =\begin{cases}
      O(k^{-1}),&p>2,\\
      -\beta+O(k^{-1}),&1<p<2 .
     \end{cases}
 \eqn{roots}
$$
Write $G_i$ for $Y_{k,i}$ multiplied by a bounded scalar coefficient depending
continuously on $s$, and let $g_{k,s}=\sum_i G_i$. We emphasize that the finite
approximations below can be made uniform in $s$. Indeed, by compactness we need only
approximate a finite number of functions in the image of $P$ and then combine their
coefficients by means of a partition of unity on $P$. The use of linear combinations
here is legitimate since we are working with the linearized equation.

For $p>2$, use Lemma~\ref{modes} to arrange $\|g_{k,s}-f_s\|_\infty\le\eta$ for all
large $k$. Set
$$
                         w_1=\sum_i e^{\tau_i z}G_i .
 \eqn{dir}
$$
The constant mode is allowed, with $\tau=0$. The trace of $w_1$ is exactly $g_{k,s}$.

When $1<p<2$, we first approximate $h_s$ in $L^{p'}$ by $c_\infty g_s$, where $g_s$
is a finite linear combination of the limiting eigenfunctions. This is possible since
$c_\infty$ is bounded and positive a.e., so that $c_\infty C(S_0)$ is dense in
$L^{p'}(S_0)$. In the outward case, we also subtract from $g_s$ its
$c_\infty$-weighted average. Since $\int_{S_0}h_s=0$, this changes the approximation
error by at most a fixed factor. Thus we may arrange $\|c_\infty g_s-h_s\|_{p'}<\eta$
in either case.

We now replace the limiting modes by the corresponding eigenfunctions at level $k$
and, in the outward case, subtract the $c$-weighted average. By~\eqref{measure} and
uniform convergence of the finite sums, these averages converge to their limiting
values. Consequently, $g_{k,s}\to g_s$ uniformly and, in the outward case, only modes
with positive eigenvalue occur. For $1<p<2$ we take
$$
                         w_1=\sum_i \tau_i^{-1}e^{\tau_i z}G_i .
 \eqn{neu}
$$
Its trace is $O(k^{-1})$, whereas the normal component at zero of its linearized flux
$$
                    J_1=e^{\beta z}\operatorname{diag}(c,B_\sigma)
                                                  \mathcal D w_1
$$
is $c g_{k,s}$. For $s_k\to s$ this converges weakly in $L^{p'}$ to $c_\infty g_s$.
The omission of the constant mode in the outward singular case ensures that every
retained flux rate $\beta+\tau_i$ is nonzero.

In both cases $\Div J_1=0$. By~\eqref{der} and~\eqref{roots}, the coefficients of the
separated terms in $\mathcal D w_1$ have angular derivatives of order $l$ bounded by
$C_l k^l$, including $l=0$. Their exponential rates are $(1-\delta)k+O(1)$.

\subsection{The order of the expansion}

We next determine the number of corrections required to control the integral
in~\eqref{pair}. Relative to the principal gradient, the first correction gains a
factor $e^{-\delta kz}$, up to a factor $e^{Cz}$ independent of $k$. Since the
difference in Young's inequality is quadratic in the relative flux error near
equality, a relative error of order $N+1$ contributes, to leading order in the
exponent,
$$
                          e^{[p-2(N+1)\delta]kz}.
$$
We choose the smallest integer $N$ making this exponent negative, namely
$$
          N=\left\lfloor\frac{p}{2\delta}\right\rfloor,\qquad
                          p-2(N+1)\delta<0 .
 \eqn{N}
$$
In particular the first variation suffices throughout $4/3<p<4$. At either endpoint
one further correction is needed for this estimate.

For functions $w_2,\ldots,w_N$ to be determined, let $J_j$ be the coefficient of
$\eps^j$ in the Taylor expansion at zero of
$$
        e^{az}\B\left(\sigma,\mathcal D U+
                         \sum_{i=1}^N\eps^i\mathcal D w_i\right).
 \eqn{series}
$$
Here $J_0=F_X(\mathcal D U)$ and $J_1$ is the field just constructed. The expansion
at zero is well defined since $\mathcal D U$ never vanishes on the cylinder.

\begin{lemma}\label{corrections}
For $2\le j\le N$ one can choose $w_j$ so that every $J_j$ is divergence free. Each
$w_j$ is a sum of finitely many terms $e^{\rho z}Y(\sigma)$ with
$$
            \rho=(1-j\delta)k+O(1),\qquad
          |\nabla_\sigma^lY|\le C_l k^{l-1}\quad(l\ge0).
 \eqn{rates}
$$
Each $J_j$ of order $j\ge2$ is a sum of divergence-free fields of the form
$e^{(\beta+\rho)z}P(\sigma)$ with $|P|\le C\alpha$. The numbers of terms are bounded
independently of $k$, and all choices depend continuously on $s$.
\end{lemma}
\begin{proof}
For every $r\ge1$, homogeneity and the scaled derivative estimates following
Lemma~\ref{poles} give
$$
       |\nabla_\sigma^l[D_X^r\B(\sigma,V(\sigma))]|
               \le C_{r,l} k^l \alpha H^{1-r}\le C'_{r,l} k^l\alpha .
 \eqn{tensor}
$$
Here we used $H\ge c_0'>0$. The last inequality allows us to use constant barriers at
every order.

Suppose the preceding terms have been constructed. At order $j$ the unknown enters
linearly as $e^{\beta z}\operatorname{diag}(c,B_\sigma)\mathcal D w_j$. Each known
term has the form
$$
 \frac{e^{(a+(q-r)k)z}}{r!}D_X^r\B(\sigma,V)
                [\mathcal D w_{i_1},\ldots,\mathcal D w_{i_r}],
   \qquad r\ge2,\quad i_1+\cdots+i_r=j,\quad i_\nu\ge1.
$$
Selecting a separated term in each factor gives
$$
       e^{(\beta+\rho)z}P,\qquad
       \rho=\sum_{\nu=1}^r\rho_\nu-(r-1)k=(1-j\delta)k+O(1),
       \qquad |\nabla_\sigma^lP|\le C_l k^l\alpha .
$$
The last estimate follows from~\eqref{tensor} and the induction hypothesis. Cancel
the divergence of this term by adding $e^{\rho z}Y$ to $w_j$, where
$$
 -\Div_\sigma(B_\sigma\nabla_\sigma Y)-\rho(\beta+\rho)cY
                      =\Div_\sigma P^\sigma+(\beta+\rho)P^z.
 \eqn{forced}
$$

The critical point in the induction is the sign of the zeroth order term
in~\eqref{forced}. For $2\le j\le N$, the definition of $\delta$ and~\eqref{N} give
$$
       \min\{1,q\}<j\delta\le\frac p2
                   =\frac{1+q}{2}<\max\{1,q\}.
$$
Thus the two factors $1-j\delta$ and $q-j\delta$ have opposite signs. It follows that
$$
         -\frac{\rho(\beta+\rho)}{k^2}
                       \longrightarrow -(1-j\delta)(q-j\delta)>0
                           \qquad(2\le j\le N).
 \eqn{coercive}
$$
In particular, every equation of the form~\eqref{forced} which occurs in the
construction is coercive for all sufficiently large $k$.

For fixed $k$ we therefore obtain a unique smooth solution on $S_0$. Upon division
of~\eqref{forced} by $\alpha$, the right-hand side is bounded by $Ck$, while the
zeroth order coefficient is bounded below by a positive multiple of $k^2$. Comparison
with the constants $\pm C/k$ gives~\eqref{rates} for $l=0$. To obtain the derivative
estimates, write $\sigma=\exp_{\sigma_0}(y/k)$ and set $Z(y)=kY(\sigma)$.
Dividing~\eqref{forced} by $k\alpha(\sigma_0)$ gives a uniformly elliptic equation
for $Z$ on $|y|<c_0/4$. The coefficients and the right-hand side have bounded
derivatives of every fixed order, uniformly in $k$ and $\sigma_0$. Interior estimates
yield the remaining bounds in~\eqref{rates}. In particular, the coefficient of the
corrected field is bounded by $C\alpha$.

Summing over the finitely many products proves the induction. The rates depend only
on $k$ and the chosen modes. The dependence on the initial scalar coefficients is
polynomial, by linearity of~\eqref{forced}.
\end{proof}

\subsection{Estimate of the variational error}

We can now put together the preceding estimates. The only region where the corrected
gradient may vanish is a strip of width $O(k^{-1})$ adjacent to the interface. There
we shall estimate the integrand directly.

\begin{proof}[Proof of Lemma~\ref{fields}]
Set $W=U+\sum_{j=1}^Nw_j$ and $J=\sum_{j=0}^N J_j$. From~\eqref{rates},~\eqref{roots}
and $\alpha=e^{a\chi}H^b$ we have for $z\ge0$
$$
 \begin{aligned}
 |\mathcal D w_j|&\le C e^{(1-j\delta)kz+C_0z}
                                             &&(1\le j\le N),\\
 |J_j|&\le C H^q e^{(q-j\delta)kz+C_0z}        &&(0\le j\le N).
 \end{aligned}
 \eqn{orders}
$$
At zero, $|U|\le H/k$, $|\mathcal R\mathcal D U|=H$ and the higher corrections are
$O(k^{-1})$. This proves the trace bounds in~\eqref{pair} and~\eqref{size} by
Lemma~\ref{poles}. For $p>2$ it gives the asserted trace approximation
by~\eqref{dir}. All correction rates are strictly smaller than $k$ for large $k$,
giving~\eqref{leading}.

A separated divergence-free field $e^{\kappa z}P(\sigma)$ satisfies
$$
                        \kappa P^z=-\Div_\sigma P^\sigma .
 \eqn{weak}
$$
Consequently, if $\kappa\ne0$, then for every smooth $\zeta$ on $S_0$,
$$
        \left|\int_{S_0}P^z\zeta\,d\sigma\right|
             \le\frac{\|P^\sigma\|_{p'}}{|\kappa|}
                             \|\nabla_\sigma\zeta\|_p.
$$
Taking $\zeta\equiv1$ gives the zero mean condition. Indeed, the rates $qk+a$ for
$J_0$, $\beta+\tau_i$ for $J_1$, and $\beta+\rho$ for the higher order terms are all
nonzero in the outward case. Moreover, the rates of $J_0$ and of all $J_j$ with
$j\ge2$ tend to infinity in absolute value, by the formula for $J_0$
and~\eqref{coercive}. Since the coefficients are uniformly bounded in $L^{p'}$
by~\eqref{orders} and Lemma~\ref{poles}, the same estimate and a density argument
give weak convergence of the corresponding normal components to zero. For $1<p<2$ we
are thus left precisely with the weak limit obtained from~\eqref{neu}.

It remains to estimate the integral in~\eqref{pair}. Set
$$
  g=e^{kz}H,\quad r=e^{-\delta kz+C_0z},\quad
  X=\frac{\mathcal D U}{g},\quad E_j=\frac{\mathcal D w_j}{g r^j},
$$
increasing $C_0$ if necessary. By~\eqref{orders} the $E_j$ are uniformly bounded and
$|X|$ is bounded above and away from zero. For $z\ge L_0/k$, choosing first $L_0$ and
then $k$ sufficiently large, we can make $r$ uniformly small. Hence $X+\sum_{j=1}^N
t^j E_j$ stays in a fixed annulus for $0\le t\le r$. At $t=r$ this
proves~\eqref{size}. Furthermore, the function
$$
          \Phi(t)=\B\left(\sigma,X+\sum_{j=1}^N t^j E_j\right)
$$
has uniformly bounded derivatives up to order $N+1$ on this interval. By homogeneity
and the definition of $J_j$ in~\eqref{series},
$$
 F_X(\mathcal D W)=e^{az}g^q\Phi(r),\qquad
 J=e^{az}g^q\sum_{j=0}^N\frac{\Phi^{(j)}(0)}{j!}\,r^j.
$$
Taylor's formula in one variable now gives
$$
               |F_X(\mathcal D W)-J|
                    \le C e^{az}g^q r^{N+1}.
$$
Increasing $L_0$ if necessary, we may assume this error is at most half the size of
$F_X(\mathcal D W)$. On the segment joining $F_X(\mathcal D W)$ to $J$, the Hessian
of $F^*$ has norm bounded by $C e^{-az}g^{2-p}$, by homogeneity and uniform
invertibility of $\mathcal R$. Since $\G(\mathcal D W,\cdot)$ and its first
derivative vanish at $F_X(\mathcal D W)$, a second application of Taylor's formula
yields
$$
 \G(\mathcal D W,J)
    \le C e^{az}g^p r^{2(N+1)}
    \le C H^p \exp\!\left(\big([p-2(N+1)\delta]k+C_2\big)z\right).
$$
By~\eqref{N} and Lemma~\ref{poles} the integral on this region is $O(k^{-1})$. On the
remaining strip $0\le z\le L_0/k$, the gradient and flux are bounded respectively by
$CH$ and $CH^q$. The gap there is at most $CH^p$, giving the same integral bound.
This last estimate also covers every possible zero of the corrected gradient. The
proof of the lemma, and hence of Theorem~\ref{runge}, is complete.
\end{proof}

\section{Interpolation and the recovery of inclusions}\label{apps}

Theorem~\ref{jets} makes essential use of the continuous dependence on the data in
Theorem~\ref{runge}. For Theorem~\ref{inverse}, it will suffice to approximate two
affine functions on disjoint compact sets.

\subsection{Prescribed values and gradients}

We first allow the prescribed values and gradients to vary in a small neighborhood of
the original data. The approximation can then be made exact by a suitable choice of
the perturbed data.

\begin{proof}[Proof of Theorem~\ref{jets}]
Set $d_z=(a_z,b_z)$ and consider the compact metric space
$$
                 P=\prod_{z\in Z}\overline B_{\R^{n+1}}(d_z,1).
$$
Indeed, $Z$ is at most countable, and we endow $P$ with the product topology. Given
$s=(s_z)_{z\in Z}\in P$, write $s_z=(\alpha_z,\beta_z)$ and prescribe, in a
neighborhood of $z$, the affine function
$$
                     \ell_{z,s}(x)=\alpha_z+\beta_z\cdot(x-z).
$$

Let $R_j\nearrow\infty$ be such that $\partial B_{R_j}\cap Z=\varnothing$. Around the
finitely many points of $Z$ in $B_{R_1}$ and in each of the annuli
$B_{R_{j+1}}\setminus\overline B_{R_j}$, choose pairwise disjoint closed balls
contained in the respective open sets. At the first step we apply Theorem~\ref{runge}
to the affine functions on the small balls in $B_{R_1}$, taking zero if there are no
such balls. Having obtained the family $v_{j,s}$, we prescribe $v_{j,s}$ on
$\overline B_{R_j}$ and the new affine data on the small balls in the next annulus.
The set of approximation is, at each step, a finite union of pairwise disjoint closed
balls and therefore has connected complement.

Choose the successive errors summable, with sum smaller than $1/2$. By construction
$v_{j,s}$ converges in $C^1_{\mathrm{loc}}(\R^n)$, uniformly with respect to $s$, to
a continuous family of entire $p$-harmonic functions $v_s$. For each $z\in Z$ we have
$$
           E_z(s)=(v_s(z),Dv_s(z)),\qquad |E_z(s)-s_z|<1/2 .
$$
Consequently
$$
                     s\longmapsto\big(s_z+d_z-E_z(s)\big)_{z\in Z}
$$
defines a continuous map of $P$ into itself. To see that this map has a fixed point,
enumerate $Z$, keep all but the first $m$ coordinates fixed at their centers and
apply Brouwer's theorem to the first $m$ components. By compactness, a subsequence of
the resulting points converges in $P$. Its limit satisfies $E_z(s)=d_z$ for every
$z\in Z$, as desired. For a finite set $Z$, a single application of
Theorem~\ref{runge} followed by the same fixed point argument suffices, thus
preserving polynomial growth.
\end{proof}

\subsection{A characterization of the inclusion}

The functional $\mathcal Q_\gamma$ in~\eqref{response} is finite on the trace space
of $W^{1,p}(\Omega)$, since any extension of the datum may be cut off to zero in a
neighborhood of $S$. For uniformly elliptic conductivities, the weak formulation of
the equation for the minimizer $v_f$ gives
$$
              \langle\Lambda_\gamma f,f\rangle
          =\int_\Omega\gamma|Dv_f|^p=\mathcal Q_\gamma(f).
$$
In particular, it suffices to know the scalar quantity on the left for the boundary
traces of the entire functions provided by Theorem~\ref{runge}.

\begin{proof}[Proof of Theorem~\ref{inverse}]
Fix a compact set $A\subset\R^n$ with connected complement. We claim that $S\subset
A$ if and only if, for each bounded open neighborhood $O$ of $A$, there exists
$C_O<\infty$ such that
$$
        |\mathcal Q_\gamma(f)-\mathcal Q_1(f)|
                         \le C_O\int_O|Du|^p\,dx
 \eqn{test}
$$
for all entire $p$-harmonic functions $u$ of polynomial growth, where
$f=u|_{\partial\Omega}$. In particular $\mathcal Q_1(f)=\int_\Omega |Du|^p$.

Suppose first that $S\not\subset A$. By the definition of essential support, there
exists a closed ball $B'\subset\Omega\setminus A$ such that
$|B'\cap\{\gamma\ne1\}|>0$. By the geometric observation in Section~\ref{geom}, we
may enlarge $A$ to a compact neighborhood $A'$ with connected complement, still
disjoint from a slightly larger ball concentric with $B'$. The complement of $A'\cup
B'$ is connected. Indeed, paths meeting $B'$ can be modified inside the larger ball
so as to avoid $B'$. We now fix $O=\operatorname{int}A'$. By Theorem~\ref{runge},
there exists a sequence of entire $p$-harmonic functions $u_j$ of polynomial growth
satisfying
$$
                \|u_j\|_{1,A'}+\|u_j-x_1\|_{1,B'}\longrightarrow0.
$$

The following monotonicity inequalities, cf.~\cite{bhks}, remain valid in the present
generality.
$$
 \begin{aligned}
  \mathcal Q_1(f)-\mathcal Q_\gamma(f)
      &\ge \int_\Omega(1-\gamma)|Du|^p &&(0\le\gamma\le1),\\
  \mathcal Q_\gamma(f)-\mathcal Q_1(f)
      &\ge (p-1)\int_\Omega(1-\gamma^{-1/(p-1)})|Du|^p
                                                 &&(1\le\gamma\le\infty).
 \end{aligned}
 \eqn{mon}
$$
The first inequality follows by taking $u$ as a competitor in~\eqref{response}. To
establish the second, let $F=\A(Du)$. For any $v$ with trace $f$ and finite energy,
Young's inequality gives
$$
          \gamma|Dv|^p\ge p F\cdot Dv
                      -(p-1)\gamma^{-1/(p-1)}|Du|^p,
$$
with the convention $\infty^{-1/(p-1)}=0$ and $Dv=0$ a.e.\ on $\{\gamma=\infty\}$.
Integration and the identity $\int_\Omega F\cdot Dv=\mathcal Q_1(f)$ yield the second
inequality in~\eqref{mon}.

Applying~\eqref{mon} to $u_j$ and restricting the integral to $B'$, we see that the
left-hand side of~\eqref{test} stays bounded away from zero, whereas
$\int_O|Du_j|^p\to0$. This contradicts~\eqref{test} for the fixed neighborhood $O$.

Conversely, let $S\subset A$ and fix a bounded open neighborhood $O$ of $A$. We give
a local argument which applies even when the conductivity vanishes or becomes
infinite. Choose a smooth open set $D$ with $S\Subset D\Subset O\cap\Omega$, and thin
disjoint inner collars $L_i$ of the connected components of $\partial D$, disjoint
from $S$. Set $L=\bigcup_iL_i$. Let $0\le\chi\le1$ be a smooth cutoff, identically
one outside $D$ and zero on $D\setminus L$, with $D\chi$ supported in $L$.

For $\gamma\ge1$, on each connected component $D_j$ of $D$ replace $u$ by
$$
                       \chi u+(1-\chi)u_{D_j},
$$
where $u_{D_j}$ denotes the average of $u$ over $D_j$. The resulting competitor is
constant near $S$ on each component and agrees with $u$ outside $D$. Its gradient in
$D$ is supported in the collars, where $\gamma=1$ a.e. Hence, by Poincar\'e's
inequality on each $D_j$,
$$
          0\le\mathcal Q_\gamma(f)-\mathcal Q_1(f)
                 \le C_D\int_D|Du|^p.
$$

For $\gamma\le1$, the corresponding argument uses the flux. Since $F=\A(Du)$ is
divergence free in the entire space,
$$
                     \int_{L_i}F\cdot D\chi=0
                                      \qquad\hbox{for every }i .
 \eqn{collar}
$$
Indeed, the flux of $F$ through each connected component of $\partial D$ vanishes
separately. This follows by mollifying $F$ and applying the divergence theorem in the
bounded region enclosed by the component. Applying the same argument to $\chi F$ on
$L_i$ \mbox{yields}~\eqref{collar}. It is precisely here that the availability of entire
background solutions is useful, since the region enclosed by a boundary component
need not be contained in $\Omega$.

For any $v$ of trace $f$, test with $(1-\chi)v$ to obtain
$$
       \mathcal Q_1(f)=\int_\Omega F\cdot Dv
                    =\int_\Omega \chi F\cdot Dv+\int_L v F\cdot D\chi .
$$
By~\eqref{collar} we may subtract from $v$ its mean on each collar in the last
integral. Poincar\'e's inequality bounds the sum of the two collar contributions in
absolute value by $C_D\|F\|_{L^{p'}(L)}\|Dv\|_{L^p(L)}$. Applying Young's inequality
on $L$ and on $\Omega\setminus D$ separately, we find
$$
 \mathcal Q_1(f)\le
 \frac1p\int_{(\Omega\setminus D)\cup L}|Dv|^p
       +\frac1{p'}\int_{\Omega\setminus D}|Du|^p+C_D\int_L|Du|^p .
$$
Since $\gamma=1$ a.e.\ on $(\Omega\setminus D)\cup L$, we may bound the first term by
$\frac1p\int_\Omega\gamma|Dv|^p$ and the second by $\mathcal Q_1(f)/p'$. Taking the
infimum over $v$ and rearranging, we conclude that
$$
          0\le\mathcal Q_1(f)-\mathcal Q_\gamma(f)
                   \le C_D\int_L|Du|^p,
$$
which proves~\eqref{test} also in the insulating case.

Finally, $\widehat S$ is the smallest compact set with connected complement
containing $S$. Indeed, for any such set $A$, the complement of $A$ is contained in
the unbounded component of $\R^n\setminus S$. Thus $\widehat S$ is precisely the
intersection of all compact sets $A$ with connected complement
satisfying~\eqref{test}. This concludes the proof of Theorem~\ref{inverse}.
\end{proof}

\section*{Acknowledgements} 

{\small\setlength{\rightskip}{0pt plus .4em}
\noindent\textbf{Funding.}\quad D.~Pellegrino is supported by Grants \mbox{No.~406457/2023-9}
(\mbox{CNPq/MCTI} N\textsuperscript{o}~10/2023), \mbox{No.~403964/2024-5}
(\mbox{MCTI/CNPq} N\textsuperscript{o}~16/2024), and \mbox{No.~305807/2025-0} from the
Conselho Nacional de Desenvolvimento Cient\'ifico e Tecnol\'ogico (CNPq,
Brazil). E.~Teixeira gratefully acknowledges support from the Grayce B. Kerr
Chair funds at Oklahoma State University.

\medskip
\noindent\textbf{AI disclosure.}\quad During the preparation of this work, the authors used ChatGPT (OpenAI) as an auxiliary tool
in developing and simplifying the proofs, checking references and routine  \LaTeX{} typesetting. We take full responsibility for its contents. \par}

\bibliographystyle{amsplain}

\end{document}